\documentclass[12pt, reqno]{amsart}
\usepackage{amsmath, amsthm, amscd, amsfonts, amssymb, graphicx, color}
\usepackage[bookmarksnumbered, colorlinks, plainpages]{hyperref}

\newtheorem{theorem}{Theorem}[section]
\newtheorem{lemma}[theorem]{Lemma}
\newtheorem{proposition}[theorem]{Proposition}

\theoremstyle{definition}
\newtheorem{definition}[theorem]{Definition}
\newtheorem{example}[theorem]{Example}

\theoremstyle{remark}
\newtheorem{remark}[theorem]{Remark}
\numberwithin{equation}{section}

\begin{document}

\title[Generalized modular metric spaces and topological properties]
{Generalized modular metric spaces and topological properties}
\author[H. Nematy]{H. Nematy}

\address{Hajar Nematy \\ Department of Mathematics and Computer
Sciences, Hakim Sabzevari University, Sabzevar, P.O. Box 397, IRAN}
\email{ \rm hajar.nematy@hsu.ac.ir}

\author[T. L. Shateri]{T. L. Shateri}

\address{Tayebe Lal Shateri \\ Department of Mathematics and Computer
Sciences, Hakim Sabzevari University, Sabzevar, P.O. Box 397, IRAN}
\email{ \rm t.shateri@hsu.ac.ir; shateri@ualberta.ac.ir}

\thanks{*The corresponding author:
t.shateri@gmail.com; t.shateri@hsu.ac.ir  (Tayebe Lal Shateri)}
 \maketitle

\begin{abstract}
In this paper, we introduce the notion of a generalized modular metric space, which combines the parameter-dependent structure of modular metric spaces with a generalized triangle inequality involving an auxiliary function $\Phi$. We provide several examples to illustrate the proposed structure and investigate its fundamental topological properties. In particular, we study the topology induced by $\Phi$-modular open balls, establish its basis and Hausdorff properties, and examine convergence, Cauchy sequences, and completeness. Finally, we establish a Baire-type theorem for complete generalized modular metric spaces.

\noindent
\textbf{Mathematics Subject Classification (2020):}
46A80; 54E35.

\noindent
\textbf{Keywords:}
Generalized modular metric space, Modular convergence, Topology, Completeness, Baire category theorem.
\end{abstract}

\section{\bf Introduction}\vskip 2mm
Modular spaces constitute an important class of nonlinear spaces and provide a useful framework for studying problems in which the classical norm structure is not appropriate. The theory of modular spaces was initiated by Nakano \cite{NA} and subsequently developed by Luxemburg, Koshi, Shimogaki, Yamamuro, and others \cite{L,KS,YA}. In recent decades, modular spaces have found applications in several areas of functional analysis, particularly in the theory of Orlicz spaces and interpolation theory, see \cite{AB,KR,MA,O}. The flexibility of modular structures makes them suitable for investigating convergence, completeness, and other analytic properties beyond the classical normed-space setting.

The notion of a metric modular was introduced by Chistyakov  \cite{VY1}. A metric modular generalizes the classical notion of a metric by incorporating an additional positive parameter into the distance function. Unlike an ordinary metric, a metric modular depends on an additional positive parameter and satisfies a generalized triangle inequality involving this parameter. This framework has been used to investigate fundamental notions such as convergence, completeness, and the associated topological structure.

On the other hand, several generalizations of metric spaces have been introduced by modifying the classical triangle inequality. In particular, the notion of a $\Phi$-metric space was introduced  by Das et al.~ \cite{DK}, in which the triangle inequality is expressed through an auxiliary function $\Phi:X^3\to[0,\infty)$. This function controls the deviation from the usual triangle inequality and provides a flexible setting for extending metric-space arguments. Recently, Mushaandja and Olela-Otafudu \cite{MU} investigated the topology induced by modular metrics and established its metrizability, providing further insight into the topological properties of modular metric spaces.

The combination of these two directions naturally leads to the study of generalized modular metric spaces. Several examples and fundamental results concerning modular-type spaces, including completeness and Baire-type properties, can be found in \cite{TAN}. These results motivate us to consider a broader framework in which the modular triangle inequality is replaced by a generalized inequality involving an auxiliary function $\Phi$. 

Motivated by the development of metric modular spaces and $\Phi$-metric spaces, we introduce the notion of a generalized modular metric space and investigate its fundamental properties. More precisely, we consider a function \(w_\Phi:(0,\infty)\times X\times X\to[0,\infty]\) that satisfies the definiteness and symmetry conditions of a metric modular, while its generalized triangle inequality includes an additional term involving an auxiliary function \(\Phi\). This function is required to satisfy suitable compatibility conditions, as specified in Definition \ref{def1}. We then study the basic properties of this framework, with particular emphasis on its induced topology, convergence, completeness, and Baire-type properties.

Our first objective is to establish the basic properties of this new structure. We show, in particular, that for fixed $x,y\in X$, the mapping $ \lambda\mapsto w_{\Phi,\lambda}(x,y) $ is non-increasing. Throughout the paper, we also assume the continuity of this mapping with respect to $\lambda$. Several examples are presented to demonstrate that the class of generalized modular metric spaces contains natural constructions obtained from metric modulars and modular functions.

We next investigate the topology generated by a generalized modular metric. For $x\in X$, $r>0$, and $\lambda>0$, we define the corresponding open ball by $ B_{\Phi,\lambda}(x,r)$. We prove that these balls generate a topology $\tau_{w_\Phi}$ on $X$. Moreover, every generalized modular metric open ball is open, and the family of all such balls forms a basis for the induced topology. We further show that the induced topology is both Hausdorff and regular. These results show that the generalized triangle inequality involving $\Phi$ is sufficiently strong to retain several fundamental separation properties of ordinary metric spaces.

Another important part of the paper concerns convergence and Cauchy sequences. We prove that this notion of convergence is equivalent to convergence in the topology $\tau_{w_\Phi}$. Consequently, the induced topology provides a natural topological interpretation of modular convergence.
We also establish the uniqueness of limits and show that 
every convergent sequence is $w_\Phi$-Cauchy.

Finally, we introduce $w_\Phi$-completeness and establish a Baire-type result in this generalized setting. Specifically, for an $w_\Phi$-complete generalized modular metric space, we prove that the intersection of any countable collection of dense $w_\Phi$-open subsets is dense in $X$. This result extends the classical Baire category principle to the framework of generalized modular metric spaces and demonstrates that the proposed structure retains important topological properties associated with complete metric-type spaces. 

The paper is organized as follows. In Section 1, we recall the necessary concepts concerning modular spaces, metric modular spaces, and $\Phi$-metric spaces. In Section 2, we introduce generalized modular metric spaces and give some examples in these spaces. In Section 3, we investigate the topology induced by a generalized modular metric, including its basis and separation properties. Finally, we study convergence, Cauchy sequences, completeness, and establish the Baire-type theorem.

In what follows, we give the definition of modular spaces. For more details see \cite{M}.
\begin{definition}\label{D}
Let $\mathcal{X}$ be an arbitrary vector space.\\
(a) A functional $\rho: \mathcal{X}\to [0,\infty]$ is called a modular if for arbitrary $x, y \in \mathcal{X}$,\\
 (i) $\rho(x)=0$ if and only if $x=0$,\\
 (ii) $\rho(\alpha x)=\rho(x)$ for every scalar $\alpha$ with $|\alpha|=1$,\\
 (iii) $\rho(\alpha x+ \beta y)\leq \rho(x)+\rho(y)$ for all $\alpha,\beta\geq 0$ with $\alpha+\beta=1$,\\
(b) if (iii) is replaced by \\
 (iii)$^{'}$ $\rho(\alpha x+ \beta y)\leq \alpha \rho(x)+\beta \rho(y)$ for all $\alpha,\beta \geq 0$ with $\alpha+\beta=1$,\\
then we say that $\rho$ is a convex modular.
\end{definition}
If $\rho$ is a modular, the corresponding modular space is the
vector space $\mathcal{X}_{\rho}$ given by
\begin{eqnarray*}
\mathcal X_{\rho}=\left\{x \in \mathcal X:\quad \lim_{\lambda\to 0}\rho(\lambda x)=0 \right\}.
\end{eqnarray*}
Let $\rho$ be a convex modular, the modular space
$\mathcal{X}_{\rho}$ can be equipped with a norm called the
Luxemburg norm, defined by
\begin{eqnarray*}
\|x\|_{\rho}=\inf\left\{\lambda > 0 \quad ;\quad \rho\left(\frac{x}{\lambda}\right)\leq 1\right\}.
\end{eqnarray*}

Here, we recall the definition of a metric modular on a nonempty set, which introduced in \cite{VY1}.
\begin{definition}
Let $\mathcal X$ be a nonempty set. A function 
$w:(0,\infty)\times\mathcal X\times\mathcal X\to[0,\infty]$ written as 
$(\lambda,x,y)\mapsto w_{\lambda}(x,y)$, is called a metric modular if for all $x,y,z\in\mathcal X$ and $\lambda,\mu>0$ satisfies the following conditions:\\
$(i)\; w_{\lambda}(x,y)=0 \;\text{if and only if}\; x=y,$\\
$(ii)\; w_{\lambda}(x,y)=w_{\lambda}(y,x)$, for all $\lambda>0$ and $x,y\in\mathcal X$.\\
$(iii)\; w_{\lambda+\mu}(x,y)\leq w_{\lambda}(x,z)+w_{\mu}(y,z)$, for all $\lambda,\mu>0$ and $x,y,z\in\mathcal X$.
\end{definition}
A metric modular space is an ordered pair $(\mathcal X,w)$, where $\mathcal X$ is a set and $w$ is a metric modular on $\mathcal X$.
\begin{example}
Let $(\mathcal X,d)$ be a metric space with metric $d$ and at least two points. Then $w_{\lambda}^1(x,y)=\frac{d(x,y)}{\lambda}$ is a simple example of metric modulars on a set $\mathcal X$.
\end{example}
Das et al. \cite{DK} introduced the notion of a $\Phi$-metric space by modifying the classical triangle inequality in the definition of a metric space.
\begin{definition}\cite[Example 3.2]{DK}
Let $\mathcal X$ be a nonempty set. A $\Phi$-metric is a function $d_{\Phi}:\mathcal X\times\mathcal X\to\mathbb R^{\geq 0}$ satisfying the following properties:\\
$(d_{\Phi}1)\; d_{\Phi}(x,y)=0$ if and only if $x=y$,\\
$(d_{\Phi}2)\; d_{\Phi}(x,y)=d_{\Phi}(y,x)$, for all $x,y\in\mathcal X$.\\
$(d_{\Phi}3)\; d_{\Phi}(x,y)\leq d_{\Phi}(x,z)+d_{\Phi}(z,y)+\Phi(x,y,z)$,  for all $x,y,z\in\mathcal X$, 

where $\Phi:\mathcal X^3\to\mathbb R^{\geq o}$ is a function satisfying
\begin{align*}
&(\Phi 1)\; \Phi(x,y,z)=0\; \text{if}\; x=z\; \text{or}\; y=z,\\
&(\Phi 2)\; \Phi(x,y,z)=\Phi(y,x,z),\\
&(\Phi 3)\; \text{for all}\; \epsilon>0 \;\text{there exists}\; \delta>0\; \text{such that}\; \Phi(x,y,z)<\epsilon\; \text{whenever}\; d_{\Phi}(x,z)<\delta \;\text{or}\\
&\qquad d_{\Phi}(y,z)<\delta\; \text{for all}\; x,y,z\in\mathcal X.
\end{align*}
The pair $(\mathcal X,d_{\Phi})$ is called a $\Phi$-metric space. 
\end{definition}
\begin{example}\cite{DK}
If $d$ be a metric on a nonempty set $\mathcal X$ then $d_{\Phi}$,
defined by \\$d_{\Phi}(x,y)=(d(x,y))^2$ 
for all $x,y\in\mathcal X$, is a $\Phi$-metric on $\mathcal X$, with $\Phi(x,y,z)=2\sqrt{d_{\Phi}(x,z)d_{\Phi}(z,y)}$.
\end{example}
\section{generalized modular metric spaces}
In this section, we introduce the notion of a generalized modular metric and establish some of its basic properties. We first recall the necessary definitions and conditions concerning  metric modulars and the function $\Phi$. Then, we investigate the properties of generalized modular metrics and provide several examples illustrating the proposed framework. Finally, we study the topology induced by a generalized modular metric and discuss fundamental notions such as convergence, Cauchy sequences, and completeness.
\begin{definition}\label{def1}
Let $\mathcal X$ be a nonempty set. A generalized modular metric is a function $w_{\Phi}:(0,\infty)\times\mathcal X\times\mathcal X\to\mathbb [0,\infty]$ defined as $(\lambda,x,y)\mapsto w_{\Phi,\lambda}(x,y)$, satisfying the following properties:\\
$(w_1)\; w_{\Phi,\lambda}(x,y)=0$ if and only if $x=y$,\\
$(w_2)\;w_{\Phi,\lambda}(x,y)=w_{\Phi,\lambda}(y,x)$,\\
$(w_3)\; w_{\Phi,\lambda+\mu}(x,y)\leq w_{\Phi,\lambda}(x,z)+w_{\Phi,\mu}(z,y)+\Phi(x,y,z)$, for all $\lambda,\mu>0$ and $x,y,z\in\mathcal X$, 

where $\Phi:\mathcal X^3\to\mathbb R^{\geq o}$ is a function satisfying
\begin{align*}
&(\Phi_1)\; \Phi(x,y,z)=0\; \text{if}\; x=z\; \text{or}\; y=z,\\
&(\Phi_2)\; \Phi(x,y,z)=\Phi(y,x,z),\\
&(\Phi_3)\; \text{for all}\; \varepsilon>0 \;\text{there exists}\; \delta>0\; \text{such that}\; \Phi(x,y,z)<\varepsilon\; \text{whenever}\; w_{\Phi,\lambda}(x,z)<\delta \;\text{or}\\
&\quad w_{\Phi,\lambda}(y,z)<\delta\; \text{for all}\; x,y,z\in\mathcal X, \lambda>0.
\end{align*}

The pair $(\mathcal X,w_{\Phi})$ is called a generalized modular metric space.
\end{definition}
\begin{remark}
The condition \((\Phi_1)\) is redundant in Definition \ref{def1}, since it follows from \((\Phi_3)\) and condition \((w_1)\). Indeed, let \(x,y,z\in X\). If \(x=z\) or \(y=z\), then \(w_{\Phi,\lambda}(x,z)=0\) or \(w_{\Phi,\lambda}(y,z)=0\), respectively, for every \(\lambda>0\). Hence, by \((\Phi_3)\), for every \(\varepsilon>0\), we have
\[
\Phi(x,y,z)<\varepsilon.
\]
Consequently, \(\Phi(x,y,z)=0\), which proves \((\Phi_1)\).
\end{remark}
The following proposition is an immediate consequence of the definitions.
\begin{proposition}
Let $(X,w_\Phi)$ be a generalized modular metric space. The following statements hold.
\begin{enumerate}
\item If $\Phi(x,y,z)=0$ for all $x,y,z\in X$, then
$w_\Phi$ is a metric modular on $X$.

\item Let $d_\Phi$ be a $\Phi$-metric on $X$, and define
\[
w_{\Phi,\lambda}(x,y)=d_\Phi(x,y)
\]
for all $\lambda>0$ and $x,y\in X$. Then
$w_\Phi$ is a generalized modular metric on $X$.
\end{enumerate}
\end{proposition}
By $(\Phi_1)$ in Definition (\ref{def1}), we get the following result.
\begin{lemma}\label{lem2.3}
Let $(\mathcal X,w_\Phi)$ be a generalized modular metric space. Then, for
every $x,y\in\mathcal X$, the function 
$ \lambda\mapsto w_{\Phi,\lambda}(x,y)$ 
is non-increasing on $(0,\infty)$. More precisely, if 
$0<\lambda_1<\lambda_2$, then $w_{\Phi,\lambda_2}(x,y)
\leq w_{\Phi,\lambda_1}(x,y)$.
\begin{proof}
Let $0<\lambda_1<\lambda_2$ and put 
$\mu=\lambda_2-\lambda_1>0$. By $(w_3)$, with $z=y$, we obtain 
\begin{align*}
w_{\Phi,\lambda_2}(x,y)
&=
w_{\Phi,\lambda_1+\mu}(x,y)\\
&\leq
w_{\Phi,\lambda_1}(x,y)
+
w_{\Phi,\mu}(y,y)
+
\Phi(x,y,y).
\end{align*}
Since $w_{\Phi,\mu}(y,y)=0$ and $\Phi(x,y,y)=0$, 
it follows that $w_{\Phi,\lambda_2}(x,y)
\leq w_{\Phi,\lambda_1}(x,y)$. 
Hence $\lambda\mapsto w_{\Phi,\lambda}(x,y)$ is non-increasing.
\end{proof}
\end{lemma}
{\bf Continuity assumption.} Throughout the remainder of this paper, unless otherwise stated, we assume that for every $x,y\in\mathcal X$, the mapping $\lambda\mapsto w_{\Phi,\lambda}(x,y)$ is continuous on $(0,\infty)$.

\begin{remark} The continuity assumption with respect to the parameter \(\lambda\) is not needed in the verification of the topology axioms in Theorem \ref{th3.2} or in the proof of the monotonicity property established in Lemma \ref{lem2.3}. It is explicitly used in Theorem \ref{th3.4} to obtain a parameter \(\lambda'<\lambda\) for which \(w_{\Phi,\lambda'}(x,y)<r\), and in Lemma \ref{lem3.5} to obtain a parameter \(\Lambda>\lambda_0\) satisfying \(w_{\Phi,\Lambda}(x,y)>r\). Thus, the continuity assumption is essential to the proofs of these two preliminary results as currently presented, and several subsequent topological results depend on it indirectly through these results.
In fact, the proofs of Theorem \ref{th3.4} and Lemma \ref{lem3.5} require only the corresponding one-sided persistence properties of the strict inequalities with respect to the parameter \(\lambda\), rather than the full continuity of the mapping \(\lambda\mapsto w_{\Phi,\lambda}(x,y)\).
\end{remark}
\begin{example}
Let $\mathcal X=\mathbb{R}$. For every $\lambda>0$ and
$x,y\in \mathcal X$, define
$$
w_{\Phi,\lambda}(x,y)
=
a({\lambda})
\min\{|x-y|^2,1\},
$$
where $a({\lambda})=\left(1+\frac{1}{1+\lambda}\right)$. Moreover, define $\Phi:\mathcal X^3\to\mathbb{R}^{\geq0}$
by
$$
\Phi(x,y,z)
=
4\min\{|x-z|,1\}
\min\{|y-z|,1\}.
$$
We show that $w_{\Phi}$ is a
generalized modular metric on $\mathcal X$.

Clearly, $(w_1)$ and $(w_2)$ hold. To verify the generalized triangle inequality,
put
$$
q(x,y)=\min\{|x-y|^2,1\}.
$$
For all $x,y,z\in\mathbb{R}$, we have
$$
\begin{aligned}
q(x,y)
\leq q(x,z)+q(z,y)+
2\min\{|x-z|,1\}
\min\{|y-z|,1\}.
\end{aligned}
$$
Since $a$ is decreasing and
$1<a(\lambda)<2$, it follows that
$$
\begin{aligned}
w_{\Phi,\lambda+\mu}(x,y)
&\leq a(\lambda+\mu)q(x,z)
+a(\lambda+\mu)q(z,y)\\
&\quad+
2a(\lambda+\mu)
\min\{|x-z|,1\}
\min\{|y-z|,1\}\\
&\leq w_{\Phi,\lambda}(x,z)
+w_{\Phi,\mu}(z,y)+\Phi(x,y,z)
\end{aligned}
$$
for all $\lambda,\mu>0$. It remains to verify $(\Phi_3)$. Let
$\varepsilon>0$ and choose $\delta=\min\left\{\frac12,
\frac{\varepsilon^2}{64}\right\}$. 
If $w_{\Phi,\lambda}(x,z)<\delta$,
then
$$
\min\{|x-z|^2,1\}<\delta,
$$
because $a(\lambda)>1$. Hence
$$
\min\{|x-z|,1\}<\sqrt{\delta}.
$$
Consequently,
$$
\begin{aligned}
\Phi(x,y,z)
\leq 4\min\{|x-z|,1\}
<4\sqrt{\delta}\leq\frac{\varepsilon}{2}
<\varepsilon.
\end{aligned}
$$
The same argument applies if
$w_{\Phi,\lambda}(y,z)<\delta$.
Thus, $(\Phi_3)$ holds with $\delta$
independent of $\lambda$.

Finally, the map
$\lambda\mapsto w_{\Phi,\lambda}(x,y)$
is continuous for every $x,y\in X$.
Therefore, all the required conditions hold.
\end{example}
\begin{remark}
For every $\lambda>0$, the function
$w_{\Phi,\lambda}$ is not a metric.
Indeed,
$$
w_{\Phi,\lambda}(0,1)
=a(\lambda),
$$
whereas
$$
\begin{aligned}
w_{\Phi,\lambda}(0,\frac12)
+w_{\Phi,\lambda}(\frac12,1)
=\frac{a(\lambda)}4+\frac{a(\lambda)}4
=\frac{a(\lambda)}2.
\end{aligned}
$$
Since $a(\lambda)>0$, the ordinary triangle
inequality fails. Moreover, $\Phi$ is not
identically zero.
\end{remark}
\begin{example}
Let
$$
\mathcal X=\ell^2=
\left\{x=\{x_n\}_{n\geq 1}:
\sum_{n=1}^{\infty}|x_n|^2<\infty\right\}.
$$
For $x=\{x_n\}_{n\geq 1}$ and
$y=\{y_n\}_{n\geq 1}$ in $\mathcal X$, define
$$
q(x,y)=
\sum_{n=1}^{\infty}
\frac{1}{2^n}
\min\{|x_n-y_n|^2,1\}.
$$
For every $\lambda>0$, let
$$
w_{\Phi,\lambda}(x,y)
=(1+e^{-\lambda})q(x,y),
$$
and define $\Phi:\mathcal X^3\to\mathbb{R}^{\geq 0}$ by
$$
\begin{aligned}
\Phi(x,y,z)
=4\sum_{n=1}^{\infty}\frac{1}{2^n}
\min\{|x_n-z_n|,1\}
{}\cdot{}&
\min\{|y_n-z_n|,1\}.
\end{aligned}
$$
We show that $w_{\Phi}$ is a
generalized modular metric on $\mathcal X$.

Since
$$
0\leq q(x,y)\leq
\sum_{n=1}^{\infty}\frac{1}{2^n}=1,
$$
the series defining $q$ converges.
Moreover,
$$
q(x,y)=0\iff x=y,
$$
and $q(x,y)=q(y,x)$. Consequently,
$w_{\Phi,\lambda}$ satisfies
conditions $(w_1)$ and $(w_2)$.

To prove $(w_3)$, observe that, for
all $a,b\geq 0$,
$$
\begin{aligned}
\min\{(a+b)^2,1\}
\leq \min\{a^2,1\}
+\min\{b^2,1\}
+2\min\{a,1\}\min\{b,1\}.
\end{aligned}
$$
Using $|x_n-y_n|\leq |x_n-z_n|+|z_n-y_n|$,
we obtain
$$
q(x,y)\leq q(x,z)+q(z,y)
+\frac12\Phi(x,y,z).
$$
Put $a(\lambda)=1+e^{-\lambda}$.
Since $a$ is non-increasing and $1<a(\lambda)<2$,
we have
$$
\begin{aligned}
w_{\Phi,\lambda+\mu}(x,y)
&\leq a(\lambda+\mu)q(x,z)
+a(\lambda+\mu)q(z,y)+\frac{a(\lambda+\mu)}{2}\Phi(x,y,z)\\
&\leq w_{\Phi,\lambda}(x,z)
+w_{\Phi,\mu}(z,y)+\Phi(x,y,z).
\end{aligned}
$$
Thus, condition $(w_3)$ holds.

By definition, $(\Phi_1)$ and $(\Phi_2)$ hold. It remains to verify $(\Phi_3)$. By the
Cauchy--Schwarz inequality,
$$
\Phi(x,y,z)
\leq 4\sqrt{q(x,z)q(y,z)}.
$$
Since $q(y,z)\leq 1$, we get
$$
\Phi(x,y,z)\leq 4\sqrt{q(x,z)}.
$$
Let $\varepsilon>0$ and choose $\delta=\min\left\{\frac12,
\frac{\varepsilon^2}{32}\right\}$. If $w_{\Phi,\lambda}(x,z)<\delta$,
then $q(x,z)<\delta$, because
$1+e^{-\lambda}>1$. Therefore,
$$
\Phi(x,y,z)<4\sqrt{\delta}<\varepsilon.
$$
The same argument applies if
$w_{\Phi,\lambda}(y,z)<\delta$.
Thus, $(\Phi_3)$ holds with $\delta$
independent of $\lambda$. Therefore, $w_{\Phi}$ is a
generalized modular metric on $X$.
\end{example}
\begin{remark}
For each $\lambda>0$, the function
$w_{\Phi,\lambda}$ is not a metric.
Indeed, let $x=(0,0,\ldots)$,
$y=(1,0,\ldots)$, and
$z=(\frac12,0,\ldots)$. Then
$$
q(x,y)=\frac12,
\qquad
q(x,z)=q(z,y)=\frac18.
$$
Consequently,
$$
w_{\Phi,\lambda}(x,y)
>
w_{\Phi,\lambda}(x,z)
+w_{\Phi,\lambda}(z,y).
$$
Moreover, $\Phi$ is not identically zero.
\end{remark}
\begin{example}
Let $X=\mathbb{N}_0=\{0,1,2,\ldots\}$. Define
$w_{\Phi,\lambda}:X\times X\to[0,\infty)$ by
\[
w_{\Phi,\lambda}(x,y)
=(1+e^{-\lambda})d(x,y),
\qquad \lambda>0,
\]
where $d:X\times X\to[0,\infty)$ is given by
\[
d(x,y)=
\begin{cases}
0, & x=y,\\
3, & \{x,y\}=\{0,2\},\\
1, & \text{otherwise}.
\end{cases}
\]
Define $\Phi:X\times X\times X\to[0,\infty)$ by
\[
\Phi(x,y,z)=
\begin{cases}
4, & \text{if }x,y,z\text{ are pairwise distinct},\\
0, & \text{otherwise}.
\end{cases}
\]

We show that $w_\Phi$ is a generalized modular metric
but not a metric modular.

Clearly, conditions $(w_1)$ and $(w_2)$ hold.

To verify $(w_3)$, let $x,y,z\in X$ and
$\lambda,\mu>0$. Put $a(t)=1+e^{-t}$ for $t>0$.
Then $a$ is decreasing and $1<a(t)<2$.

First, suppose that $x,y,z$ are pairwise distinct.
Since $d(x,y)\leq 3$, we have
\[
w_{\Phi,\lambda+\mu}(x,y)
=a(\lambda+\mu)d(x,y)<6.
\]
Moreover, $d(x,z)\geq 1$ and $d(z,y)\geq 1$, and hence
\[
\begin{aligned}
&w_{\Phi,\lambda}(x,z)
+w_{\Phi,\mu}(z,y)+\Phi(x,y,z)\\
&\qquad=a(\lambda)d(x,z)
+a(\mu)d(z,y)+4\\
&\qquad>1+1+4=6.
\end{aligned}
\]
Therefore, $(w_3)$ holds whenever $x,y,z$ are
pairwise distinct.

Now suppose that at least two of the points coincide.
If $x=z$, then $\Phi(x,y,z)=0$ and
\[
\begin{aligned}
w_{\Phi,\lambda+\mu}(x,y)
&=a(\lambda+\mu)d(x,y)\\
&\leq a(\mu)d(z,y)\\
&=w_{\Phi,\mu}(z,y),
\end{aligned}
\]
because $a(\lambda+\mu)\leq a(\mu)$.
If $y=z$, similarly, 
$w_{\Phi,\lambda+\mu}(x,y)
=w_{\Phi,\lambda}(x,z)$. Finally, if $x=y$, then
$w_{\Phi,\lambda+\mu}(x,y)=0$, so
$(w_3)$ holds holds for all $x,y,z\in X$ and $\lambda,\mu>0$.

By the definition of $\Phi$, conditions $(\Phi_1)$ and $(\Phi_2)$ hold. To verify $(\Phi_3)$, let $\varepsilon>0$ and choose
$\delta=1$. For every $\lambda>0$ and $x\ne y$,
\[
w_{\Phi,\lambda}(x,y)
=(1+e^{-\lambda})d(x,y)>1.
\]
Consequently,
$w_{\Phi,\lambda}(x,z)<\delta$ implies $x=z$,
and $w_{\Phi,\lambda}(y,z)<\delta$ implies $y=z$.
In either case, $\Phi(x,y,z)=0<\varepsilon$.
Therefore, $(\Phi_3)$ holds. Hence, $w_\Phi$ is a
generalized modular metric.

Finally, take $x=0$, $y=1$, $z=2$, and
$\lambda=\mu=1$. Then
\[
w_{\Phi,2}(0,2)=3(1+e^{-2}),
\]
whereas
\[
w_{\Phi,1}(0,1)+w_{\Phi,1}(1,2)
=2(1+e^{-1}).
\]
Since
\[
3(1+e^{-2})>2(1+e^{-1}),
\]
we obtain
\[
w_{\Phi,2}(0,2)>
w_{\Phi,1}(0,1)+w_{\Phi,1}(1,2).
\]
Thus, the modular triangle inequality fails, and
$w_\Phi$ is not a metric modular.
\end{example}
\begin{remark}
Every modular metric is a generalized modular metric by taking
$\Phi(x,y,z)=0$ for all $x,y,z\in X$. However, the converse
does not hold in general. Indeed, the preceding example
provides a generalized modular metric that does not satisfy the
triangle inequality required for a metric modular.
Therefore, the class of generalized modular metrics strictly
contains the class of modular metrics.
\end{remark}
\section{Topology induced by a generalized modular metric}
In this section, we investigate the topological properties induced by a generalized modular metric on $X$. In particular, we introduce the topology generated by the generalized modular metric and establish some fundamental properties of its open sets and open balls. We also show that the family of generalized modular metric balls forms a basis for this topology.

To study the topological structure of generalized modular metric spaces, we define open and closed balls as given below.
In the sequel, let $(\mathcal X,w_{\Phi})$ be a generalized modular metric space and $\lambda>0$. 
\begin{definition}
For $x\in\mathcal X$ and $r>0$ we define $w_{\Phi}$-open ball with center $x$ and radius r as:
$$B_{\Phi,\lambda}(x,r)=\{y\in\mathcal X: w_{\Phi,\lambda}(x,y)<r\}.$$
\end{definition}
\begin{theorem}\label{th3.2}
Let $(\mathcal X,w_{\Phi})$ be a generalized modular metric space. Define
$$\tau_{w_{\Phi}}=\{U\subseteq \mathcal X: \forall x\in U  \exists\lambda>0, r>0 \;\text{such that}\; B_{\Phi,\lambda}(x,r)\subseteq U\}.$$
Then, $\tau_{w_{\Phi}}$ is a topology on $\mathcal X$.
\begin{proof}
We verify the axioms of a topology. 

$(i)$ It is clear that $\varnothing,\mathcal X\in\tau_{w_\Phi}$. 

$(ii)$ Let $\{U_i\}_{i\in I}$ be an arbitrary family of
sets in $\tau_{w_\Phi}$, and put
$U=\bigcup_{i\in I}U_i$.
If $U=\varnothing$, then $U\in\tau_{w_\Phi}$ by (i).
Otherwise, let $x\in U$. Then there exists $i_0\in I$
such that $x\in U_{i_0}$.
Since $U_{i_0}\in\tau_{w_\Phi}$, there exist
$\lambda>0$ and $r>0$ such that
\[
B_{\Phi,\lambda}(x,r)\subseteq U_{i_0}\subseteq U.
\]
Thus $U\in\tau_{w_\Phi}$.

$(iii)$ Let $U_1,U_2\in\tau_{w_\Phi}$. It is enough to show that  $U=U_1\cap U_2\in\tau_{w_\Phi}$. 
If $U=\varnothing$, then $U\in\tau_{w_\Phi}$ by (i).
Suppose that $U\ne\varnothing$, and let $x\in U$.
Since $x\in U_1$ and $x\in U_2$, there exist
$\lambda_1,\lambda_2>0$ and $r_1,r_2>0$ such that
\[
B_{\Phi,\lambda_1}(x,r_1)\subseteq U_1
\quad\text{and}\quad
B_{\Phi,\lambda_2}(x,r_2)\subseteq U_2.
\]
Set $\lambda=\min\{\lambda_1,\lambda_2\}$ and $r=\min\{r_1,r_2\}$. By Lemma \ref{lem2.3}, since $\lambda\leq\lambda_i$ for
$i=1,2$, we have
$$w_{\Phi,\lambda_i}(x,y)
\leq w_{\Phi,\lambda}(x,y)\qquad (i=1,2).$$
Consequently, if $y\in B_{\Phi,\lambda}(x,r)$, then
$$w_{\Phi,\lambda_i}(x,y)
\leq w_{\Phi,\lambda}(x,y)
<r\leq r_i,\qquad (i=1,2).$$
It follows that
$$B_{\Phi,\lambda}(x,r)
\subseteq U_1\cap U_2=U.$$
Hence $U\in\tau_{w_\Phi}$. Therefore, $\tau_{w_\Phi}$ is a topology on $X$.
\end{proof}
\end{theorem}
\begin{definition}
Let $(\mathcal X,w_{\Phi})$ be a generalized modular metric space and $A\subseteq\mathcal X$.\\
$(i)\; A$ is $w_{\Phi}$-open if $A\in\tau_{w_{\Phi}}$.\\
$(ii)\; A$ is $w_{\Phi}$-closed if $\mathcal X\setminus A\in\tau_{w_{\Phi}}$.\\
$(iii)\; A$ is called bounded if there exists $\lambda>0$ and $r>0$ such that $w_{\Phi,\lambda}(x,y)<r$, for all $x,y\in A$.\\
$(iv)\; A$ is called $w_{\Phi}$-compact if for every collection $\mathcal U$ of $w_{\Phi}$-open subsets of $\mathcal X$ with $A\subseteq \bigcup_{U\in\mathcal U}U$, there exists a finite subset $F$ of $\mathcal U$ such that $A\subseteq \bigcup_{U\in F}U$.
\end{definition}
Now, we want to show that the set of all open balls form a basis for $\tau_{w_{\Phi}}$. First, we prove the next result.

\begin{theorem}\label{th3.4}
Every $w_{\Phi}$-open ball is an $w_{\Phi}$-open set.
\begin{proof}
Let $B_{\Phi,\lambda}(x,r)$ is an open ball, for some $x\in\mathcal X$ and $\lambda>0$. Let $y\in B_{\Phi,\lambda}(x,r)$, then $w_{\Phi,\lambda}(x,y)<r$. First, we show that there exists $\lambda'<\lambda$ such that $$w_{\Phi,\lambda}(x,y)\leq w_{\Phi,\lambda'}(x,y)<r.$$
Choose \(0<\lambda_1<\lambda\). By Lemma \ref{lem2.3}, 
$$w_{\Phi,\lambda}(x,y)
\leq w_{\Phi,\lambda_1}(x,y).$$
If \(w_{\Phi,\lambda_1}(x,y)<r\), set
\(\lambda'=\lambda_1\). Otherwise, 
$w_{\Phi,\lambda_1}(x,y)\geq r$. Since $$w_{\Phi,\lambda}(x,y)<r \leq w_{\Phi,\lambda_1}(x,y),$$ the continuity of the mapping $\lambda\mapsto w_{\Phi,\lambda}(x,y)$ implies that there exists $\lambda'\in(\lambda_1,\lambda)$ such that 
$w_{\Phi,\lambda'}(x,y)<r$. Consequently, 
$$ w_{\Phi,\lambda}(x,y) \leq w_{\Phi,\lambda'}(x,y)<r. $$
Now, let $w_{\Phi,\lambda'}(x,y)=r'$ and $\varepsilon=\frac{r-r'}{2}>0$, then by $(\Phi_3)$ there exists $\delta>0$ such that $\Phi(x,z,y)<\frac{r-r'}{2}$, whenever $w_{\Phi,\lambda}(y,z)<\delta$. Put $s=\min\{\frac{r-r'}{2},\delta\}$, we show that $B_{\Phi,\lambda-\lambda'}(y,s)\subseteq B_{\Phi,\lambda}(x,r)$. Let $z\in B_{\Phi,\lambda-\lambda'}(y,s)$, then $w_{\Phi,\lambda-\lambda'}(z,y)<s$, and so $\Phi(x,z,y)<\frac{r-r'}{2}$. Therefore we get,
\begin{align*}
w_{\Phi,\lambda}(x,z)&\leq w_{\Phi,\lambda'}(x,y)+w_{\Phi,\lambda-\lambda'}(y,z)+\Phi(x,z,y)\\
&<r'+s+\frac{r-r'}{2}\\
&\leq r.
\end{align*}
Hence $z\in B_{\Phi,\lambda}(x,r)$. Therefore $B_{\Phi,\lambda}(x,r)$ is an open set.
\end{proof}
\end{theorem}
\begin{lemma}\label{lem3.5}
Every closed ball in a generalized modular metric space is
an $w_\Phi$-closed subset of $\mathcal X$.
\end{lemma}
\begin{proof}
Let $x\in \mathcal X$, $r>0$, and $\lambda_0>0$. Consider the
closed ball
$$\overline{B}_{\Phi,\lambda_0}(x,r)=
\{z\in \mathcal X:w_{\Phi,\lambda_0}(x,z)\leq r\}.
$$
We show that its complement is $w_\Phi$-open. 
Let $y\in X\setminus\overline{B}_{\Phi,\lambda_0}(x,r)$. 
Then $w_{\Phi,\lambda_0}(x,y)>r$. 
By the continuity of the function
$\lambda\mapsto w_{\Phi,\lambda}(x,y)$,
there exists $\Lambda>\lambda_0$ such that 
$$w_{\Phi,\Lambda}(x,y)>r.$$
Choose $\lambda'$ such that $\lambda_0<\lambda'<\Lambda$, 
and put $\eta=w_{\Phi,\Lambda}(x,y)-r>0$. 
By $(\Phi_3)$, there exists $\delta>0$ such that 
$\Phi(x,y,z)<\frac{\eta}{4}$ 
whenever $w_{\Phi,\Lambda-\lambda'}(y,z)<\delta$. 
Set $s=\min\left\{\delta,\frac{\eta}{4}\right\}$. We claim that
$$
B_{\Phi,\Lambda-\lambda'}(y,s)
\cap
\overline{B}_{\Phi,\lambda_0}(x,r)
=\varnothing.
$$

Suppose, on the contrary, that there exists
$$z\in B_{\Phi,\Lambda-\lambda'}(y,s)\cap
\overline{B}_{\Phi,\lambda_0}(x,r).
$$
Then
$$
w_{\Phi,\lambda_0}(x,z)\leq r \quad\text{and}\quad w_{\Phi,\Lambda-\lambda'}(y,z)<s.$$
By the monotonicity of $w_{\Phi,\lambda}$ with respect
to $\lambda$, we have
$$
w_{\Phi,\lambda'}(x,z)
\leq w_{\Phi,\lambda_0}(x,z)
\leq r.
$$
Moreover, condition $(\Phi_3)$ gives $\Phi(x,y,z)<\frac{\eta}{4}$. Using the generalized triangle inequality, we obtain
$$
\begin{aligned}
w_{\Phi,\Lambda}(x,y)
&\leq
w_{\Phi,\lambda'}(x,z)
+w_{\Phi,\Lambda-\lambda'}(z,y)
+\Phi(x,y,z)\\
&<r+\frac{\eta}{4}+\frac{\eta}{4}\\
&=r+\frac{\eta}{2}\\
&<r+\eta\\
&=w_{\Phi,\Lambda}(x,y),
\end{aligned}
$$
which is a contradiction. Therefore,
$B_{\Phi,\Lambda-\lambda'}(y,s)\subseteq
X\setminus\overline{B}_{\Phi,\lambda_0}(x,r)$. 
Since $y$ was arbitrary, the complement of
$\overline{B}_{\Phi,\lambda_0}(x,r)$ is open.
Consequently,
$\overline{B}_{\Phi,\lambda_0}(x,r)$ is
$w_\Phi$-closed.
\end{proof}
In the following theorem, we introduce a basis for $\tau_{w_{\Phi}}$.
\begin{theorem}\label{th2}
Let $(\mathcal X,w_{\Phi})$ be a generalized modular metric space and let $\mathfrak B=\{B_{\Phi,\lambda}(x,r): x\in\mathcal X, r>0,\lambda>0\}$. Then $\mathfrak B$ is a basis for $\tau_{w_{\Phi}}$.
\begin{proof}
It is clear that for every $x\in X$, $r>0$, and $\lambda>0$,
$x\in B_{\Phi,\lambda}(x,r)$. Now, let $B_{\Phi,\lambda_1}(x,r_1)$ and
$B_{\Phi,\lambda_2}(y,r_2)$ be two elements of $\mathfrak B$, and let
$$
z\in B_{\Phi,\lambda_1}(x,r_1)
\cap B_{\Phi,\lambda_2}(y,r_2).
$$
By Theorem \ref{th3.4}, there exist $r_1',r_2'>0$ and
$\lambda_1',\lambda_2'>0$ such that
$$
B_{\Phi,\lambda_1'}(z,r_1')
\subseteq B_{\Phi,\lambda_1}(x,r_1)\quad\text{and}\quad B_{\Phi,\lambda_2'}(z,r_2')
\subseteq B_{\Phi,\lambda_2}(y,r_2).
$$
Set
$$
r=\min\{r_1',r_2'\}
\quad\text{and}\quad
\lambda=\min\{\lambda_1',\lambda_2'\}.
$$
By Lemma \ref{lem2.3}, we have
$$w_{\Phi,\lambda_1'}(t,z)
\leq w_{\Phi,\lambda}(t,z)\quad\text{and}\quad w_{\Phi,\lambda_2'}(t,z)
\leq w_{\Phi,\lambda}(t,z).
$$
Therefore, if $t\in B_{\Phi,\lambda}(z,r)$, then
$$
w_{\Phi,\lambda_1'}(t,z)
\leq w_{\Phi,\lambda}(t,z)
<r\leq r_1',
$$
which implies that
$$
t\in B_{\Phi,\lambda_1'}(z,r_1')
\subseteq B_{\Phi,\lambda_1}(x,r_1).
$$
Similarly, $t\in B_{\Phi,\lambda_2}(y,r_2)$. Consequently,
$$
B_{\Phi,\lambda}(z,r)
\subseteq
B_{\Phi,\lambda_1}(x,r_1)
\cap B_{\Phi,\lambda_2}(y,r_2).
$$
Since $z\in B_{\Phi,\lambda}(z,r)$, the family $\mathfrak B$ satisfies
the basis conditions. Therefore, $\mathfrak B$ is a basis for
$\tau_{w_\Phi}$.
\end{proof}
\end{theorem}
The next theorem is a direct result of Theorem \ref{th3.4}.
\begin{theorem}\label{th3}
Let $(\mathcal X,w_{\Phi})$ be a generalized modular metric space. Then $\tau_{w_{\Phi}}$ is Hausdorff.
\begin{proof}
Let $x,y\in\mathcal X$ with $x\neq y$. Then, for any $\lambda>0$ we have $r=w_{\Phi,\lambda}(x,y)>0$. For $\epsilon=\frac{r}{3}$, by $(\Phi_3)$ there exists $\delta>0$ such that $\Phi(x,y,z)<\frac{r}{3}$, whenever $w_{\Phi,\lambda}(y,z)<\delta$. Put $s=\min\{\frac{r}{3},\delta\}$. Then $B_{\Phi,\frac{\lambda}{2}}(x,s)\cap B_{\Phi,\frac{\lambda}{2}}(y,s)=\O$. Otherwise, if there exists \\$z\in B_{\Phi,\frac{\lambda}{2}}(x,s)\cap B_{\Phi,\frac{\lambda}{2}}(y,s)$, then we have
\begin{align*}
r&=w_{\Phi,\lambda}(x,y)\\&\leq w_{\Phi,\frac{\lambda}{2}}(x,z)+w_{\Phi,\frac{\lambda}{2}}(z,y)+\Phi(x,y,z)\\
&<s+s+\frac{r}{3}\\
&<r,
\end{align*}
and this is a contradiction. Consequently, $\tau_{w_{\Phi}}$ is Hausdorff.
\end{proof}
\end{theorem}
In the following results, we establish the regularity of generalized modular metric spaces and a separation property for subsets that are positively separated with respect to some parameter.
\begin{theorem}
 Every generalized modular metric space is regular.
 \begin{proof}
Let $A$ be a closed subset of $(\mathcal X,w_\Phi)$ and let $x\in \mathcal X\setminus A$.
Since $\mathcal X\setminus A$ is open, there exist $\lambda_0>0$ and $r_0>0$
such that 
$$B_{\Phi,\lambda_0}(x,r_0)\subseteq\mathcal X\setminus A.$$
Consequently, for every $a\in A$, we have
$$
w_{\Phi,\lambda_0}(x,a)\geq r_0.
$$
Put $r=r_0$. By condition $(\Phi_3)$, there exists $\delta>0$
such that $\Phi(u,v,w)<\frac{r}{3}$ 
whenever
$$w_{\Phi,\lambda}(u,w)<\delta
\quad\text{or}\quad w_{\Phi,\lambda}(v,w)<\delta.$$
Set $s=\min\left\{\frac{r}{3},\frac{\delta}{2}\right\}$, and define $U=B_{\Phi,\lambda_0/2}\left(x,\frac{r}{3}\right)$ 
and $V=\bigcup_{a\in A}B_{\Phi,\lambda_0/2}(a,s)$. 
By Theorem 3.4, both $U$ and $V$ are open sets. Moreover,
$x\in U$ and $A\subseteq V$. We claim that $U\cap V=\varnothing$. Suppose, to the contrary,
that there exists $c\in U\cap V$. Then there is some $a\in A$
such that
$$w_{\Phi,\lambda_0/2}(x,c)<\frac{r}{3}
\quad\text{and}\quad w_{\Phi,\lambda_0/2}(a,c)<s\leq\frac{\delta}{2}<\delta.$$
By condition $(\Phi_3)$, we obtain
$$
\Phi(x,a,c)<\frac{r}{3}.
$$
Using $(w_3)$ with
$\lambda=\mu=\lambda_0/2$, we get
$$
\begin{aligned}
w_{\Phi,\lambda_0}(x,a)
&\leq
w_{\Phi,\lambda_0/2}(x,c)
+w_{\Phi,\lambda_0/2}(c,a)
+\Phi(x,a,c)\\
&<\frac{r}{3}+s+\frac{r}{3}\\
&\leq r.
\end{aligned}
$$
This contradicts the fact that
$w_{\Phi,\lambda_0}(x,a)\geq r$ for every $a\in A$.
Therefore, $U\cap V=\varnothing$.

Hence, $x$ and $A$ have disjoint open neighborhoods, and
$(\mathcal X,w_\Phi)$ is regular.
\end{proof}
\end{theorem}
\begin{theorem}
Let $(\mathcal X,w_\Phi)$ be a generalized modular metric space. Let
$A,B\subseteq\mathcal X$ be two nonempty subsets. Suppose that there exists
$\lambda_0>0$ such that
$$
m:=\inf\{w_{\Phi,\lambda_0}(a,b):
a\in A,\ b\in B\}>0.
$$
Then there exist disjoint $w_\Phi$-open sets $U,V\subseteq \mathcal X$
such that $A\subseteq U$ and $B\subseteq V$.
\end{theorem}
\begin{proof}
Since $m>0$, condition $(\Phi_3)$ implies that there exists
$\delta>0$ such that 
$$\Phi(x,y,z)<\frac{m}{4}$$
whenever 
$w_{\Phi,\lambda}(x,z)<\delta$ or $w_{\Phi,\lambda}(y,z)<\delta$, 
for all $x,y,z\in \mathcal X$ and $\lambda>0$. 
Choose $r=\min\left\{\frac{m}{4},\frac{\delta}{2}\right\}>0$.  Define
$$U=\bigcup_{a\in A}B_{\Phi,\lambda_0/2}(a,r)\quad\text{and}\quad V=\bigcup_{b\in B}B_{\Phi,\lambda_0/2}(b,r).$$
Since every generalized modular metric open ball is open, both $U$ and
$V$ are open. Moreover, $A\subseteq U$ and $B\subseteq V$. 
We show that $U\cap V=\varnothing$. Suppose, on the contrary, that
there exists $c\in U\cap V$. Then there exist $a\in A$ and $b\in B$
such that
$$w_{\Phi,\lambda_0/2}(a,c)<r\quad\text{and}\quad w_{\Phi,\lambda_0/2}(b,c)<r.$$
Since $r<\delta$, condition $(\Phi_3)$ gives
$$
\Phi(a,b,c)<\frac{m}{4}.
$$
Using the generalized triangle inequality, we obtain
$$
\begin{aligned}
w_{\Phi,\lambda_0}(a,b)
&\leq
w_{\Phi,\lambda_0/2}(a,c)
+w_{\Phi,\lambda_0/2}(c,b)
+\Phi(a,b,c)\\
&<2r+\frac{m}{4}\\
&\leq \frac{3m}{4}\\
&<m.
\end{aligned}
$$
This contradicts the definition of $m$, according to which
$$
w_{\Phi,\lambda_0}(a,b)\geq m
$$
for every $a\in A$ and $b\in B$. Consequently, $U\cap V=\varnothing$. Therefore, $U$ and $V$ are disjoint open neighborhoods of $A$ and $B$, respectively. This completes the proof.
\end{proof}
We now turn our attention to the convergence of sequences in 
generalized modular metric spaces and investigate some of their fundamental properties.
\begin{definition}
Let $(\mathcal X,w_{\Phi})$ be a generalized modular metric space. \\
$(i)$ A sequence $\{x_n\}_{n\geq 1}$ in $\mathcal X$ is called a $w_{\Phi}$-Cauchy sequence if, $$w_{\Phi,\lambda}(x_n,x_m)\longrightarrow 0
\quad\text{for all }\lambda>0\quad\text{as }m,n\to\infty.$$
$(ii)$ A sequence $\{x_n\}_{n\geq 1}$ in $\mathcal X$ is said to $w_{\Phi}$-converge to $x$ and we write $x_n\stackrel{w_{\Phi}}{\longrightarrow}x$ if $w_{\Phi,\lambda}(x_n,x)\to 0$ for all $\lambda>0$, as $n\to\infty$.
\end{definition}
Since $(\mathcal X,\tau_{w_{\Phi}})$ is a Hausdorff topological generalized modular metric space, we immediately obtain the following result.
\begin{proposition}
Every convergent sequence in a generalized modular metric space $(\mathcal X,w_{\Phi})$  admits a unique limit.
\end{proposition}
\begin{proposition}
Let $(\mathcal X,w_{\Phi})$ be a generalized modular metric space. Then $x_n\stackrel{w_{\Phi}}{\longrightarrow}x$ if and only if $x_n\stackrel{\tau_{w_{\Phi}}}{\longrightarrow}x$.
\begin{proof}
Let $x_n\stackrel{w_{\Phi}}{\longrightarrow}x$. Fix 
$\varepsilon>0$ and $\lambda>0$. Hence there exists 
$N_0\in\mathbb N$ such that 
$w_{\Phi,\lambda}(x_n,x)<\varepsilon$ for all $n>N_0$. It implies that $x_n\in B_{\Phi,\lambda}(x,\varepsilon)$. Let $U$ be any $\tau_{w_\Phi}$-open set containing $x$.
By the definition of $\tau_{w_\Phi}$, there exist
$\lambda>0$ and $r>0$ such that
\[
B_{\Phi,\lambda}(x,r)\subseteq U.
\]
Since $x_n\to x$ in the $w_\Phi$-sense, there exists
$N\in\mathbb{N}$ such that
\[
w_{\Phi,\lambda}(x_n,x)<r
\qquad (n\geq N).
\]
Thus $x_n\in U$ for every $n\geq N$, and hence
$x_n\to x$ in $\tau_{w_\Phi}$.
Conversely, suppose that \(x_n\to x\) in
\(\tau_{w_\Phi}\). Fix \(\varepsilon>0\) and
\(\lambda>0\). By Theorem \ref{th3.4},
\(B_{\Phi,\lambda}(x,\varepsilon)\) is an
\(w_\Phi\)-open neighborhood of \(x\).
Since \(x_n\to x\) in \(\tau_{w_\Phi}\),
there exists \(N_0\in\mathbb{N}\) such that
\[
x_n\in B_{\Phi,\lambda}(x,\varepsilon)
\quad\text{for all }n\geq N_0.
\]
Consequently,
\[
w_{\Phi,\lambda}(x_n,x)<\varepsilon
\quad\text{for all }n\geq N_0.
\]

Since \(\varepsilon>0\) and \(\lambda>0\) are
arbitrary, \(x_n\to x\) in the
\(w_\Phi\text{-sense}\).
\end{proof}
\end{proposition}
\begin{proposition}
Let $(\mathcal X,w_{\Phi})$ be a generalized modular metric space. Let $\{x_n\}_{n\geq 1}$ and $\{y_n\}$ be two sequences in $\mathcal X$ such that $x_n\to x$ and $y_n\to y$. Then
$$w_{\Phi,\lambda}(x_n,y_n)\longrightarrow w_{\Phi,\lambda}(x,y)\quad\text{as }\;n\to\infty.$$
\begin{proof} 
Let $\varepsilon>0$. By the definition of the $w_{\Phi}$-metric modular, we have
\begin{align}\label{eq1}
\nonumber w_{\Phi,\lambda}(x,y)
&\leq w_{\Phi,\frac{\lambda}{3}}(x,x_n)+w_{\Phi,\frac{2\lambda}{3}}(x_n,y)
   +\Phi(x,y,x_n)\\ \nonumber
&\leq w_{\Phi,\frac{\lambda}{3}}(x,x_n)+w_{\Phi,\frac{\lambda}{3}}(x_n,y_n)
   +w_{\Phi,\frac{\lambda}{3}}(y_n,y)\\
&\quad+\Phi(x_n,y,y_n)+\Phi(x,y,x_n),
\end{align}
and
\begin{align}\label{eq2}
\nonumber w_{\Phi,\lambda}(x_n,y_n)
&\leq w_{\Phi,\frac{\lambda}{3}}(x_n,x)+w_{\Phi,\frac{2\lambda}{3}}(x,y_n)
   +\Phi(x_n,y_n,x)\\ \nonumber
&\leq w_{\Phi,\frac{\lambda}{3}}(x_n,x)+w_{\Phi,\frac{\lambda}{3}}(x,y)
   +w_{\Phi,\frac{\lambda}{3}}(y,y_n)\\
&\quad+\Phi(x,y_n,y)+\Phi(x_n,y_n,x).
\end{align}
For $\varepsilon/4>0$, there exist $\delta_1,\delta_2>0$ such that
$$\Phi(z,y,y_n)<\frac{\varepsilon}{4},
\quad
\Phi(z,y_n,y)<\frac{\varepsilon}{4}
$$
whenever $w_{\Phi,\lambda}(y_n,y)<\delta_1$, for every $z\in\mathcal X$, and
$$\Phi(x,w,x_n)<\frac{\varepsilon}{4},\quad \Phi(x_n,w,x)<\frac{\varepsilon}{4},$$
whenever $w_{\Phi,\lambda}(x_n,x)<\delta_2$, for every $w\in\mathcal X$. Set $\delta=\min\left\{\delta_1,\delta_2,\frac{\varepsilon}{4}\right\}$. Since $x_n\to x$ and $y_n\to y$, there exist $N_1,N_2\in\mathbb N$ such that 
$$w_{\Phi,\lambda}(x_n,x)<\delta \quad(n\geq N_1)$$
and
$$w_{\Phi,\lambda}(y_n,y)<\delta \quad(n\geq N_2).$$
Let $N=\max\{N_1,N_2\}$. Then, for every $n\geq N$,
$$\Phi(x,y,x_n),\,
\Phi(x_n,y,y_n),\,
\Phi(x_n,y_n,x),\,
\Phi(x,y_n,y)
<\frac{\varepsilon}{4}.$$
Fix $\lambda>0$. Let $0<\eta<\lambda/2$.
By the triangle inequality, we have
\[
\begin{aligned}
w_{\Phi,\lambda}(x_n,y_n)
&\leq w_{\Phi,\eta}(x_n,x)
+w_{\Phi,\lambda-\eta}(x,y_n)
+\Phi(x_n,y_n,x)\\
&\leq w_{\Phi,\eta}(x_n,x)
+w_{\Phi,\lambda-2\eta}(x,y)
+w_{\Phi,\eta}(y,y_n)\\
&\quad+\Phi(x_n,y_n,x)
+\Phi(x,y_n,y).
\end{aligned}
\]
Since $x_n\to x$ and $y_n\to y$ in the
$w_\Phi$-sense, condition $(\Phi3)$ implies that
the terms involving $\Phi$ tend to zero. Therefore,
\[
\limsup_{n\to\infty}w_{\Phi,\lambda}(x_n,y_n)
\leq w_{\Phi,\lambda-2\eta}(x,y).
\]

Similarly, applying the triangle inequality with
parameters $\eta$, $\lambda$, and $\eta$, we obtain
\[
\begin{aligned}
w_{\Phi,\lambda+2\eta}(x,y)
&\leq w_{\Phi,\eta}(x,x_n)
+w_{\Phi,\lambda+\eta}(x_n,y)
+\Phi(x,y,x_n)\\
&\leq w_{\Phi,\eta}(x,x_n)
+w_{\Phi,\lambda}(x_n,y_n)
+w_{\Phi,\eta}(y_n,y)\\
&\quad+\Phi(x,y,x_n)+\Phi(x_n,y,y_n).
\end{aligned}
\]
Consequently,
\[
w_{\Phi,\lambda+2\eta}(x,y)
\leq \liminf_{n\to\infty}
w_{\Phi,\lambda}(x_n,y_n).
\]
Letting $\eta\to0^+$ and using the continuity of
$t\mapsto w_{\Phi,t}(x,y)$, we conclude that
\[
\limsup_{n\to\infty}w_{\Phi,\lambda}(x_n,y_n)
\leq w_{\Phi,\lambda}(x,y)
\leq
\liminf_{n\to\infty}w_{\Phi,\lambda}(x_n,y_n).
\]
Hence,
\[
\lim_{n\to\infty}w_{\Phi,\lambda}(x_n,y_n)
=w_{\Phi,\lambda}(x,y).
\]
\end{proof}
\end{proposition}
We next introduce the notion of a Cauchy sequence, which is closely related to convergence and is fundamental in the study of completeness. Then, we examine its connection with convergence in $w_{\Phi}$-metric modular spaces.
\begin{proposition}
Every convergent sequence in a generalized modular metric  space $(\mathcal X,w_{\Phi})$ is a Cauchy sequence.
\begin{proof}
Suppose that $\{x_n\}_{n\geq 1}\subseteq\mathcal X$ $w_{\Phi}$-converges to some $x\in \mathcal X$, and
let $\varepsilon>0$ be given. For every $m,n\in\mathbb{N}$, we have
$$w_{\Phi,\lambda}(x_m,x_n)\leq w_{\Phi,\frac{\lambda}{2}}(x_m,x)
+w_{\Phi,\frac{\lambda}{2}}(x,x_n)+\Phi(x_m,x_n,x).$$
Choose $\delta>0$ such that 
$\Phi(x_m,x_n,x)<\frac{\varepsilon}{3}$  
whenever $w_{\Phi,\frac{\lambda}{2}}(x_m,x)<\delta$. Now, put 
$\beta=\min\left\{\delta,\frac{\varepsilon}{3}\right\}.$ 
Since $x_n\stackrel{w_{\Phi}}{\longrightarrow}x$, there exists $N\in\mathbb{N}$ for which 
$w_{\Phi,\frac{\lambda}{2}}(x_n,x)<\beta$ 
for every $n\geq N$. Consequently, if $m,n\geq N$, then
$$w_{\Phi,\frac{\lambda}{2}}(x_m,x)<\beta,\quad
w_{\Phi,\frac{\lambda}{2}}(x_n,x)<\beta,$$
and hence
$\varphi(x_m,x_n,x)<\frac{\varepsilon}{3}.$ It follows that
\begin{align*}
w_{\Phi,\lambda}(x_m,x_n)
&\leq w_{\Phi,\frac{\lambda}{2}}(x_m,x)
+w_{\Phi,\frac{\lambda}{2}}(x,x_n)
+\varphi(x_m,x_n,x)\\
&<\beta+\beta+\frac{\varepsilon}{3}\\
&\leq \frac{2\varepsilon}{3}+\frac{\varepsilon}{3}
=\varepsilon.
\end{align*}
Therefore, $\{x_n\}_{n\geq 1}$ satisfies the Cauchy criterion in $\mathcal X$.
\end{proof}
\end{proposition}
\begin{definition}
An $w_{\Phi}$-metric modular space is called
$w_{\Phi}$-complete if every $w_{\Phi}$-Cauchy sequence
converges in the $\tau_{w_{\Phi}}$-topology.
\end{definition}
We next establish a Baire-type result in the setting of
$w_{\Phi}$-complete generalized modular metric spaces. This result concerns the density of the intersection of countably many dense $w_{\Phi}$-open sets.
\begin{theorem}
Let $\mathcal X$ be a $w_{\Phi}$-complete generalized modular metric space. Then, the intersection of any countable collection of dense $w_{\Phi}$-open subsets of $\mathcal X$ is dense in $\mathcal X$.
\begin{proof}
Let $B_0$ be a nonempty $w_\Phi$-open subset of $X$, and let
$\{V_n\}_{n\geq 1}$ be a sequence of dense
$w_\Phi$-open subsets of $X$. For $x\in X$, $\lambda>0$, and $r>0$, write
\begin{align}
B_{\Phi,\lambda}(x,r)
&=\{y\in X:w_{\Phi,\lambda}(x,y)<r\}, \label{eq:open-ball}\\
C_{\Phi,\lambda}(x,r)
&=\{y\in X:w_{\Phi,\lambda}(x,y)\leq r\}.
\label{eq:closed-ball}
\end{align}
Since $B_0\cap V_1$ is nonempty and open, there exist
$x_1\in B_0\cap V_1$, $\mu_1>0$, and $r_1>0$ such that
\begin{equation*}
B_{\Phi,\mu_1}(x_1,r_1)\subseteq B_0\cap V_1.
\end{equation*}
Choose $\lambda_1$ and $\varepsilon_1$ such that
\begin{equation*}
0<\lambda_1<\mu_1,\qquad
0<\lambda_1<1,\qquad
0<\varepsilon_1<\min\{r_1,1\}.
\end{equation*}
By the monotonicity of $w_{\Phi,\lambda}$ with respect to
$\lambda$, we obtain
\begin{equation*}
C_{\Phi,\lambda_1}(x_1,\varepsilon_1)
\subseteq B_{\Phi,\mu_1}(x_1,r_1)
\subseteq B_0\cap V_1.
\end{equation*}
Suppose that $x_{n-1}$, $\lambda_{n-1}$, and
$\varepsilon_{n-1}$ have been chosen for some $n\geq 2$.
Since $V_n$ is dense and
$B_{\Phi,\lambda_{n-1}}(x_{n-1},\varepsilon_{n-1})$
is a nonempty open set, we can choose
\begin{equation*}
x_n\in
B_{\Phi,\lambda_{n-1}}(x_{n-1},\varepsilon_{n-1})
\cap V_n.
\end{equation*}
By the definition of the topology, there exist $\mu_n>0$
and $r_n>0$ such that
\begin{equation*}
B_{\Phi,\mu_n}(x_n,r_n)
\subseteq
B_{\Phi,\lambda_{n-1}}(x_{n-1},\varepsilon_{n-1})
\cap V_n.
\end{equation*}
Choose $\lambda_n$ and $\varepsilon_n$ satisfying
\begin{equation*}
0<\lambda_n<\min\left\{\mu_n,\frac{1}{n}\right\},
\qquad
0<\varepsilon_n<\min\left\{r_n,\frac{1}{n}\right\}.
\end{equation*}
The monotonicity of $w_{\Phi,\lambda}$ then gives
\begin{align}
C_{\Phi,\lambda_n}(x_n,\varepsilon_n)
\subseteq B_{\Phi,\mu_n}(x_n,r_n)\subseteq
B_{\Phi,\lambda_{n-1}}(x_{n-1},\varepsilon_{n-1})
\cap V_n.
\label{eq:nested-balls}
\end{align}
Thus, we obtain a sequence $\{x_n\}_{n\geq1}$ and a
nested sequence of closed balls satisfying
\eqref{eq:nested-balls}.

We next show that $\{x_n\}_{n\geq1}$ is an
$w_\Phi$-Cauchy sequence. Let $\lambda>0$ and
$\varepsilon>0$ be arbitrary. Choose $N\in\mathbb{N}$ such that
$\frac{1}{N}<\min\{\lambda,\varepsilon\}$. 
For every $n\geq N$ and every $m\geq1$, the nested
inclusions imply that 
$x_{n+m}\in C_{\Phi,\lambda_n}(x_n,\varepsilon_n)$. 
Since $\lambda_n<1/n<\lambda$, the monotonicity of
$w_{\Phi,\lambda}$ yields
\begin{align}
w_{\Phi,\lambda}(x_n,x_{n+m})
&\leq w_{\Phi,1/n}(x_n,x_{n+m}) \notag\\
&\leq w_{\Phi,\lambda_n}(x_n,x_{n+m}) \notag\\
&\leq \varepsilon_n
<\frac{1}{n}
\leq \frac{1}{N}
<\varepsilon.
\end{align}
Hence $\{x_n\}_{n\geq1}$ is an $w_\Phi$-Cauchy sequence.  Since $X$ is $w_\Phi$-complete, there exists $x\in X$
such that $x_n\longrightarrow x
\quad\text{in }\tau_{w_\Phi}$. Fix $n\geq1$. The nested inclusions imply that for every $k\geq n$, 
$x_k\in C_{\Phi,\lambda_n}(x_n,\varepsilon_n)$. 
By Lemma \ref{lem3.5}, the set
$C_{\Phi,\lambda_n}(x_n,\varepsilon_n)$ is closed.
Since $x_k\to x$, it follows that 
$x\in C_{\Phi,\lambda_n}(x_n,\varepsilon_n)$. 
Consequently, $x\in V_n$ for every $n\geq1$, and
$x\in B_0$. Therefore,
\begin{equation*}
B_0\cap\bigcap_{n=1}^{\infty}V_n\neq\varnothing.
\end{equation*}
Since $B_0$ was an arbitrary nonempty
$w_\Phi$-open subset of $X$, we conclude that
$\bigcap_{n=1}^{\infty}V_n$ is dense in $X$.
\end{proof}
\end{theorem}
\begin{remark} The results obtained in this paper show that the generalized modular metric provides a natural framework in which both topological and fixed point properties can be investigated. In particular, the topology induced by a generalized modular metric is compatible with the notions of convergence, Cauchy sequences, and completeness considered in this setting. These properties provide a suitable foundation for establishing fixed point results for various classes of mappings. Thus, the framework developed here can be further applied to the study of nonlinear problems in generalized modular metric spaces. \end{remark}

\end{document}